\documentclass[11pt,reqno]{amsart} 

\usepackage[dvipsnames]{xcolor}
\usepackage[colorlinks, allcolors = blue,citecolor = Orange]{hyperref}
\usepackage{fullpage}
\usepackage{bbm}
\usepackage{amsmath}
\usepackage{amsthm}
\usepackage{stmaryrd}
\theoremstyle{definition}
\newtheorem{defi}{Definition}[section]
\theoremstyle{plain}
\newtheorem{lem}[defi]{Lemma}
\newtheorem{thm}[defi]{Theorem} 
\theoremstyle{remark}
\newtheorem*{re}{Remark}

\newcommand{\N}{\mathbb{N}}
\newcommand{\R}{\mathbb{R}}
\renewcommand{\S}{\mathbb{S}}
\newcommand{\1}{\mathbbm{1}}
\renewcommand{\epsilon}{\varepsilon}
\renewcommand{\phi}{\varphi}

\newcommand{\polar}{^\circ}
\newcommand{\scalar}[2]{\langle #1,#2\rangle}
\newcommand{\tend}[1]{\underset{#1\to\infty}{\rightarrow}}

\title{A note on the Blaschke--Santaló inequality for unconditional measures}
\author{R.~Cai}
\address{Univ Gustave Eiffel, Univ Paris Est Creteil, CNRS, LAMA UMR8050,
F-77447, Marne-la-Vallée, France.}
\email{ric.cai@univ-eiffel.fr}
\date{\today}

\begin{document}

\begin{abstract}
    We extend the symmetric Blaschke--Santaló inequality to the setting of an unconditional measure $\mu$, whose density $\psi$ is a quasi-concave function such that $(t_1,\dots,t_n)\mapsto \psi(e^{t_1},\dots, e^{t_n})$ is log-concave, thus extending a conjecture due to Cordero-Erausquin for this class of measures.
    We also prove that this conjecture restricted to uniform measures on  symmetric convex bodies in any dimension directly implies the full conjecture for even log-concave measures.
\end{abstract}

\maketitle

\section{Introduction}
One of the most famous inequalities in convex geometry is the (symmetric) Blaschke--Santaló inequality, which states that when $K\subset \R^n$ is a symmetric convex body, one has 
\[|K||K\polar|\leq |B_2^n|^2.\]
This inequality was first proved by Blaschke \cite{Bla17} in dimensions $2$ and $3$. Santaló \cite{San} extended this inequality to arbitrary dimensions. In 2002, Cordero-Erausquin \cite{Dario} conjectured that one can replace the Lebesgue measure with an even log-concave measure $\mu$. Namely, if $K\subset \R^n$ is a symmetric convex body and $\mu$ is an even log-concave measure, do we have 
\[\mu(K)\mu(K\polar)\leq \mu(B_2^n)^2? \tag{$\star$} \label{Dario}\]
If a measure $\mu$ satisfies \eqref{Dario} for every symmetric convex body $K$, we say that $\mu$ satisfies the Blaschke--Santaló inequality.
In the same article, Cordero-Erausquin established this inequality when $K$ is a complex ball and $\mu$ is a measure on $\mathbb{C}^n$ which has some special properties satisfied by $\mu=\gamma_{2n}$. He also noticed that, using Steiner symmetrizations as in \cite{MP}, the Gaussian measure satisfies the Blaschke--Santaló inequality.
In \cite[Corollary 2]{FM07}, \eqref{Dario} was proved when $K$ is an unconditional convex body and $\mu$ is an unconditional measure whose density $\psi$ satisfies the condition that $(t_1,\dots,t_n)\mapsto \psi(e^{t_1},\dots, e^{t_n})$ is log-concave. 
In \cite{K07}, \eqref{Dario} was shown for a measure whose density is of the form $x\mapsto\int_0^{+\infty} t^{n+1} e^{-\alpha t^2} e^{-W(tx)}dt$ where $W$ is an even, convex function and $\alpha>0$.
The Blaschke--Santaló inequality was proved for any measure whose density is of the form $\phi(\|x\|_2)$ with $\phi$ decreasing on $\R_+$ and $t\mapsto \phi(e^t)$ log-concave in \cite{CFPP} and for $\mu$ being an unconditional log-concave measure in \cite[Theorem 7]{FMZ}, \cite{MY}. Recently, \cite{BPS} showed \eqref{Dario} for $K$ being a symmetric, isotropic convex body and $\mu$ with density $\psi(x) = \scalar{x}{u}^2$. Finally, very recently \cite{Rotem} established the Cordero-Erausquin conjecture: \eqref{Dario} holds for all even log-concave measures. 

In our first main result, we show that, for unconditional measures, one can weaken the concavity assumption.
\begin{thm} \label{BS} 
    Let $K$ be a symmetric convex body in $\R^n$ and $\mu$ be a measure whose density $\psi$ is unconditional, quasi-concave and such that $(t_1,\dots,t_n)\mapsto \psi(e^{t_1},\dots, e^{t_n})$ is log-concave. Then,
    \[\mu(K)\mu(K\polar)\leq \mu(B_2^n)^2.\]
\end{thm}

Notice that if $\mu$ is a log-concave and unconditional measure then it satisfies the assumptions of Theorem~\ref{BS} (see Section 2 of \cite{FM07}).
But these assumptions are more general. For example, for $n\geq 2$, the density $\psi(x)=1/(1+x_1^2+4x_2^2+\cdots+n^2x_n^2)$ satisfies our assumptions but is not log-concave and is not radially symmetric. So our Theorem \ref{BS} provides
new examples of measures satisfying \eqref{Dario}.

As in much previous work, initiated by \cite{Ball_phd} and \cite{MP}, the proof of Theorem \ref{BS} uses Steiner symmetrizations
to reduce to the unconditional case. The main new ingredient is that if $\mu$ has an unconditional and quasi-concave density, then the measure of the polar of a symmetric convex body is non-decreasing with respect to a coordinate Steiner symmetrization, thus extending a result previously known only when $\mu$ is log-concave.

The second main result 
shows that one can recover the Blaschke--Santaló inequality for even log-concave measures from the case of the uniform measures in every dimension.

\begin{thm} \label{equiv} 
    Assume that, for all $m\in\N$ and every pair of symmetric convex bodies $K,L$ in $\R^m$, \[|K\cap L| |K\polar\cap L| \leq |B_2^m \cap L|^2.\label{BS_uniform}\tag{1}\] Then, for all $n\in\N$, for every symmetric convex body $K$ in $\R^n$ and for every even log-concave measure $\mu$ on $\R^n$, \[\mu(K)\mu(K\polar)\leq \mu(B_2^n)^2.\label{BS_even} \tag{2}\] 
\end{thm}

The form \eqref{BS_uniform}, called the Blaschke--Santaló inequality for the uniform measure was already studied by several authors and is clearly a particular case of \eqref{BS_even}. In \cite{Dario} \eqref{BS_uniform} is proved for complex balls $K,L$ where $L$ is symmetric with respect to the real subspace (if $x+iy\in L$, then $x-iy\in L$). The case when $K$ and $L$ are symmetric convex bodies was shown in \cite{K07} with a factor $2^n$. Finally, \cite{FMZ,MY} have shown \eqref{BS_uniform} when $L$ is unconditional. 

Notice that even if Liran Rotem has established Cordero-Erausquin's conjecture, we believe that Theorem \ref{equiv} remains interesting especially for its proof. Following an idea of \cite{FM08}, in which we apply \eqref{BS_uniform} to two sequences of symmetric convex bodies $K\oplus_2B_2^m$ and $L_m/\sqrt{2}$ in $\R^{n+m}$, where $L_m$ is suitably designed for recovering the measure $\mu$.

\section{Preliminaries}
We denote by $\R^n$ the Euclidean space endowed with the usual scalar product $\scalar{\cdot}{\cdot}$.
The unit Euclidean ball of dimension $n$ is denoted by $B_2^n$, and the unit sphere by $\S^{n-1}$.
A convex body $K\subset\R^n$ is a compact convex set with nonempty interior. Its volume is denoted by $|K|$. In addition, if $K=-K$, then we say that $K$ is a symmetric convex body. The Minkowski functional of such a body is defined by $\|x\|_K=\min\{t\geq 0: x\in tK\}$.
The polar body of a set $K\subset\R^n$ is
\[K\polar = \{ y \in \R^n : \scalar{x}{y} \leq 1 \text{ for all } x \in K \}.\]
A function $f:\R^n\to\R_+$ is log-concave if for every $\lambda\in[0,1]$ and all $x,y\in\R^n$ with $f(x)f(y)>0$,
\[f((1-\lambda)x+\lambda y)\geq f(x)^{1-\lambda}f(y)^\lambda \]
and is quasi-concave if for every $\lambda\in[0,1]$ and all $x,y\in\R^n$,
\[f((1-\lambda)x+\lambda y)\geq \min(f(x),f(y)). \]
Moreover, $f$ is strictly quasi-concave if for every $\lambda\in (0,1)$ and $x\neq y\in\R^n$ with $f(x)f(y)>0$, one has
\[f((1-\lambda)x+\lambda y)> \min(f(x),f(y)). \]
A Borel measure is log-concave if its density is log-concave.
A function $f:\R^n\to\R$ is unconditional, if 
for every $(x_1, \dots, x_n) \in \R^n$ and $(\epsilon_1, \dots, \epsilon_n) \in \{-1,1\}^n$, one has
\[f(x_1, \dots, x_n) = f(\epsilon_1 x_1, \dots, \epsilon_n x_n).\]
A set $A$ is unconditional if the characteristic function on $A$ is unconditional and a measure $\mu$ is unconditional if its density is unconditional.

Throughout the paper, every measure is assumed to be absolutely continuous with respect to the Lebesgue measure and locally finite.

\section{Monotonicity under coordinate Steiner symmetrization}
For $u\in\S^{n-1}$, the Steiner symmetrization of a convex body $K$ with respect to $u^\bot$ is defined as $$ S_{u^\perp}(K) = \left\{ z + \frac{r-s}{2}u \mid z \in P_{u^\perp}(K)\text{ and }z+ru \in K ,z+su \in K\right\}.$$
To simplify notation, we will write $S_i$ for $S_{e_i^\perp}$ and $P_i$ for $P_{e_i^\perp}$, the orthogonal projection on $e_i^\perp$.
In this section, we first prove that if a measure has a density which is unconditional and quasi-concave, then the measure of any convex body is non-decreasing by coordinate Steiner symmetrizations. This property was already known when the density is log-concave (see \cite{FMZ}). The proof in the quasi-concave case is very similar and we detail the argument.

\begin{thm} \label{BS_1}
    Let $K$ be a convex body in $\R^n$, $\mu$ a measure on $\R^n$, whose density $\psi$ is unconditional and quasi-concave. Then, for every $i\in\{1,\dots,n\}$, one has
    \[\mu(K)\leq \mu(S_iK).\]
    Moreover, if $\psi$ is strictly quasi-concave
    then $\mu(K)=\mu(S_iK)$ if and only if $K\cap \operatorname{supp}(\mu)=S_iK\cap \operatorname{supp}(\mu)$.
\end{thm}

\begin{proof}
    Since $K$ is a convex body, there exist two concave functions $f$ and $g$ on $P_iK$ such that 
    $$K= \left\{ y+t{e_i} : y\in P_i K, -g(y) \leq t \leq f(y)\right\}.$$ Then, the Steiner symmetrization of $K$ with respect to the direction $e_i$ can be written as 
    $$S_iK = \left\{ y+t{e_i} : y\in P_iK, |t| \leq \frac{f(y) + g(y)}{2}\right\}.$$
    Let us denote by $\psi$ the density of the measure $\mu$. If we write $x=y+t{e_i}$ with $y\in P_iK$, $t\in\R$, then
    $$\mu(K) = \int_K \psi(x) dx = \int_{P_iK} \int_{-g(y)}^{f(y)} \psi_i(y,t) dt dy$$ 
    and 
    $$ \mu(S_iK) = \int_{S_iK} \psi(x) dx = \int_{P_iK} \int_{-\frac{f(y) + g(y)}{2}}^{\frac{f(y) + g(y)}{2}} \psi_i(y,t) dt dy,$$
    where $\psi_i(y,t) = \psi(y+te_i)$. 
    Let $y\in P_iK$,
    by additivity of the integral, and using the evenness property of $t \mapsto \psi_i(y,t)$, one has for every $y\in P_iK$,
    $$\int_{-\frac{f(y) + g(y)}{2}}^{\frac{f(y) + g(y)}{2}} \psi_i(y,t) dt - \int_{-g(y)}^{f(y)} \psi_i(y,t) dt 
    = \int_{g(y)}^{\frac{f(y) + g(y)}{2}} \psi_i(y,t) dt - \int_{\frac{f(y) + g(y)}{2}}^{f(y)} \psi_i(y,t) dt.$$
    By adding and removing the same term to both integrals whose integration domain has the same length, we write the previous term as
    $$\int_{g(y)}^{\frac{f(y) + g(y)}{2}} \left(\psi_i(y,t)- \psi_i\left(y,\frac{f(y) + g(y)}{2}\right)\right)dt + \int_{\frac{f(y) + g(y)}{2}}^{f(y)}\left(\psi_i\left(y,\frac{f(y) + g(y)}{2}\right) - \psi_i(y,t) \right)dt.$$
    Since $t \mapsto \psi_i(y,t)$ is non-increasing on $\R_+$ and even, both integrals are nonnegative. Thus integrating with respect to $y$, gives
    $$\mu(K)\leq \mu(S_iK).$$
    Moreover, if $\mu(K)=\mu(S_iK)$ and $\psi$ is strictly quasi-concave then
    for every $y\in P_iK$, the function defined on $\R_+$ by $t\mapsto\psi(y+te_i)$ is decreasing on its support.
    Thus, for almost every $y\in P_iK$, for almost every $t\in[\min(f(y),g(y)),\max(f(y),g(y))]$, $\psi_i(y,t) = 0$, i.e., $$\operatorname{supp}(\mu) \cap (y+\R e_i) \subset y+[-\min(f(y),g(y)),\min(f(y),g(y))]e_i.$$ Hence, we conclude that
    \[K\cap \operatorname{supp}(\mu) = S_iK\cap\operatorname{supp}(\mu).\]
    Notice that, reciprocally, if $K\cap \operatorname{supp}(\mu) = S_iK\cap\operatorname{supp}(\mu)$, one clearly has $\mu(K)=\mu(S_iK)$.
\end{proof}

For $u\in \S^{n-1}$, $t\in\R$, we denote $K(t) := \{y\in u^\perp: y+tu\in K\}$. The following well known inclusion is due to Ball \cite{Ball_phd}. He used it to give a simpler proof of the Blaschke--Santaló inequality. If $K$ is a convex body then
\begin{equation} \label{Ball inclusion} \tag{3}
    \frac{K\polar(t)+K\polar(-t)}{2} \subset (S_{u^\perp}K)\polar(t).
\end{equation}

We are now ready to prove that if a measure has a density which is unconditional and quasi-concave, then the measure of the polar of a symmetric convex body is non-decreasing by coordinate Steiner symmetrizations.

\begin{thm} \label{BS_2}
    Let $K$ be a symmetric convex body in $\R^n$, $\mu$ a measure on $\R^n$, whose density $\psi$ is unconditional and quasi-concave. Then, for every $i\in\{1,\dots,n\}$, one has
    \[\mu(K\polar)\leq \mu((S_iK)\polar).\]
    Moreover, if $\psi$ is strictly quasi-concave and positive on $S_i(K)\polar$ then one has equality if and only if $K = S_iK$.
\end{thm}

\begin{proof}
    Let us denote by $\psi$ the density of $\mu$. For $t\in\R, s\geq0$, define $L_{s,t}:=\{y\in {e_i}^\perp : \psi(y+te_i) > s\}$. In this proof, we use $K\polar(t)$ with $u=e_i$. Since $\psi$ is quasi-concave, $L_{s,t}$ is convex and using Ball's inclusion \eqref{Ball inclusion}, for every $t\in \R$, one has
    $$\frac{K\polar(t) \cap L_{s,t} +K\polar(-t) \cap L_{s,t}}{2} 
    \subset  \frac{K\polar(t)+K\polar(-t)}{2} \cap L_{s,t} 
    \subset (S_iK)\polar(t)\cap L_{s,t}.$$
    Therefore, using the Brunn--Minkowski inequality in ${e_i}^\perp$, and $K\polar(-t) = - K\polar(t)$, $L_{s,t}=-L_{s,t}$,
    $$|(S_iK)\polar(t)\cap L_{s,t}| \geq \left|\frac{K\polar(t) \cap L_{s,t} +K\polar(-t) \cap L_{s,t}}{2} \right| \geq |K\polar(t) \cap L_{s,t}|.$$
    By integrating with respect to $s$, using the Fubini--Tonelli theorem and the layer cake representation,
    $$\int_{K\polar(t)} \psi(y+te_i) dy \leq \int_{(S_iK)\polar(t)} \psi(y+te_i) dy.$$
    Finally, an integration with respect to $t$ gives the desired inequality
    \[\mu(K\polar)\leq \mu((S_iK)\polar).\]
    Moreover, if one has $\mu(K\polar) = \mu((S_iK)\polar)$ then for almost every $t\in\R, s\geq0$, one has
    \begin{equation*} \label{42} \tag{4}
        |(S_iK)\polar(t)\cap L_{s,t}| = \left|\frac{K\polar(t) \cap L_{s,t} +K\polar(-t) \cap L_{s,t}}{2} \right| = |K\polar(t) \cap L_{s,t}|.
    \end{equation*}
    Moreover, the above inequality holds for every $t\in \R$ and $s\geq 0$ by continuity. From the equality case of the Brunn--Minkowski inequality,
    the second equality (in the case $s=0$) holds if and only if there exists $c_{t}\in e_i^\perp$ such that $K\polar(t) \cap L_{0,t} =(K\polar(-t) \cap L_{0,t}) + c_{t}$. Moreover, since $\psi$ is positive on $(S_iK)\polar$, the first equality with $s=0$ gives us    
    \begin{equation} \label{equality polar} \tag{5}
    (S_iK)\polar(t) = (S_iK)\polar(t)\cap L_{0,t} = \frac{K\polar(t) \cap L_{0,t} +K\polar(-t) \cap L_{0,t}}{2} = \left(K\polar(t) \cap L_{0,t} \right) -\frac{c_{t}}{2} \quad \text{$\lambda$ a.e.}
    \end{equation} 
    Now, assume that $c_{t}\neq 0$ and let $y\in (S_iK)\polar(t)\cap L_{0,t}$. Then from the strict quasi-concavity assumption one has
    \begin{align*}
        \psi(y+te_i)
        &= \psi\left(\frac{1}{2}\left(y+\frac{c_{t}}{2}+te_i\right)+ \frac{1}{2}\left(y-\frac{c_{t}}{2}+te_i\right)\right) \\
        &> \min\left(\psi\left(y+\frac{c_{t}}{2}+te_i\right),\psi\left(y-\frac{c_{t}}{2}+te_i\right)\right).
    \end{align*}
    Using that $(S_iK)\polar(t)$ is symmetric, $\psi$ is unconditional and the equality \eqref{equality polar}, one gets
    $$\min_{y\in (S_iK)\polar(t)}\psi\left(y-\frac{c_{t}}{2}+te_i\right) = \min_{y\in (S_iK)\polar(t)} \psi\left(y+\frac{c_{t}}{2}+te_i\right) = \min_{z\in K\polar(t)} \psi(z+te_i).$$
    Therefore, using the previous inequality, one gets
    $$\min_{y\in (S_iK)\polar(t)} \psi(y+te_i) > \min_{z\in K\polar(t)} \psi(z+te_i).$$
    For every $s$ strictly between these two numbers, then on the one hand, using equality \eqref{equality polar},
    $$|(S_iK)\polar(t)\cap L_{s,t}| = \int_{(S_iK)\polar(t)} \1_{y:\psi(y+te_i)\geq s} dy = |(S_iK)\polar(t)| = |K\polar(t)\cap L_{0,t}|.$$
    On the other hand, one has
    $$|K\polar(t) \cap L_{s,t}| = \int_{K\polar(t)} \1_{y:\psi(y+te_i)\geq s} dy < |K\polar(t)\cap L_{0,t}|.$$
    This contradicts \eqref{42}, so we must have $c_{t}=0$. This gives $K = S_iK$ since they are convex bodies.
\end{proof}

\begin{proof}[Proof of Theorem \ref{BS}]
    Applying Theorems \ref{BS_1} and \ref{BS_2} to the symmetric convex body $K$, with the Steiner symmetrization $S_i$ where $i\in\{1,\dots,n\}$, one obtains 
    $$\mu(K)\mu(K\polar)\leq \mu(S(K)) \mu(S(K)\polar),$$
    where the body $S(K):=S_n\circ\cdots\circ S_1(K)$ is unconditional. 
    Thus, one can apply a result of \cite{FM07}: 
    \[\mu(K)\mu(K\polar)\leq\mu(B_2^n)^2. \qedhere\]
\end{proof}

\begin{re}
    If the support of $\mu$ is $\R^n$ we can characterize the equality case in Theorem \ref{BS}. Let $K$ be such that $\mu(K)\mu(K\polar)=\mu(B_2^n)^2$. Then, one has $\mu(K)=\mu(S(K))$. From the equality case of Theorem \ref{BS_1}, we deduce that $K=S(K)$, so $K$ is unconditional and satisfies the equality case of \cite{FM07}: there exists $(t_1,\dots,t_n)\in\R_+^n$ such that $K= \operatorname{diag}(t_1,\dots,t_n)B_2^n$ and for every $x\in K\cup K\polar\cup B_2^n$, $\psi(Px)=\psi(x)$ where $P$ is the orthogonal projection on the subspace spanned by $(e_i)_{i\in I}$ and $I=\{i\in\llbracket 1,n\rrbracket:t_i=1\}$.
\end{re}

\section{Proof of Theorem \ref{equiv}}

Let $K\subset \R^n$ and $L\subset \R^m$ be two symmetric convex bodies in different spaces.
The $\ell_2$-sum of $K$ and $L$ is defined as 
$$K\oplus_2L = \{(x,y)\in\R^{n+m} : \|x\|_K^2+\|y\|_L^2 \leq 1\}.$$ 
Note that one has $B_2^{n}\oplus_2B_2^m = B_2^{n+m}$ and $(K\oplus_2L)\polar = K\polar\oplus_2L\polar$.

\begin{lem} \label{Convergence}
    Let $K$ be a symmetric convex body in $\R^n$, let $\mu$ be a measure whose density is denoted by $\psi$ satisfying $\|\psi\|_\infty \leq 1$. For $m\geq 1$, we define
    $$L_m= \left\{(x,y)\in\R^n\times \R^m: \|y\|_2\leq 1+ \frac{\ln(\psi(x))}{m}\right\}.$$
    Then,
    $$\frac{|(\sqrt{2}(K\oplus_2B_2^m))\cap L_m|}{|B_2^m|} \tend{m} \mu(K).$$
\end{lem}

\begin{proof}
    A point $(x,y)\in \sqrt{2}(K\oplus_2B_2^m)$ means that $\|x\|_K^2 +\|y\|_2^2\leq 2$, then by the Fubini--Tonelli theorem,
    $$ |(\sqrt{2}(K\oplus_2B_2^m))\cap L_m| =  \int_{\R^n} \int_{\R^m}\1_{\|y\|_2\leq \min \left[(2-\|x\|_K^2)_+^\frac{1}{2}, \, 1+ \frac{\ln(\psi(x))}{m}\right]} dydx.$$
    The previous characteristic function appearing in the integral is the characteristic function of a Euclidean ball in $\R^m$ of radius $\min \left[(2-\|x\|_K^2)_+^\frac{1}{2}, \, 1+ \frac{\ln(\psi(x))}{m}\right]_+$. Therefore,
    $$\frac{|(\sqrt{2}(K\oplus_2B_2^m))\cap L_m|}{|B_2^m|} =  \int_{\R^n} \min \left[(2-\|x\|_K^2)_+^\frac{1}{2},1+ \frac{\ln(\psi(x))}{m} \right]^m_+ dx,$$
    where $f(x)_+ = \max(f(x),0)$. From the assumption $\|\psi\|_\infty \leq 1$, one has $1+ \frac{\ln(\psi(x))}{m} \leq 1$. Then
    splitting the integral, one can decompose it as
    $$ \int_{K} \left(1+ \frac{\ln(\psi(x))}{m}\right)^m_+ dx + \int_{\sqrt{2}K\setminus K} \min \left[(2-\|x\|_K^2)^\frac{1}{2},\left(1+ \frac{\ln(\psi(x))}{m}\right)_+ \right]^m dx. $$
    From the monotone convergence theorem, the first integral converges to the measure of $K$ and to conclude we need to prove that the second integral converges to 0. Indeed one has
    $$0\leq \int_{\sqrt{2}K\setminus K} \min \left[(2-\|x\|_K^2)^\frac{1}{2},\left(1+ \frac{\ln(\psi(x))}{m}\right)_+ \right]^m dx \leq \int_{\sqrt{2}K\setminus K} (2-\|x\|_K^2)^\frac{m}{2} dx.$$
    One concludes by the dominated convergence theorem.
\end{proof}

\begin{proof}[Proof of Theorem \ref{equiv}]
    First, if $\mu=0$, the inequality becomes trivial, then assume that $\mu\neq 0$.
    Remark that one can multiply inequality \eqref{BS_even} by a positive constant without changing the assertion.
    Since, from the log-concavity and the evenness assumptions of the density of $\mu$ which is denoted by $\psi$, one has $\|\psi\|_\infty =\psi(0)$, therefore, upon multiplying by $\frac{1}{\psi(0)}$, one can assume that $\psi(0)=1$. 
    Remark again that one can assume that $\psi=0$ outside a sufficiently large ball containing $K, K\polar, B_2^n$ without changing the assertion. For $m\geq 1$, let us define
    $$L_m= \left\{(x,y)\in\R^n\times \R^m: \|y\|_2\leq 1+ \frac{\ln(\psi(x))}{m}\right\}.$$
    From the previous remark, $\overline{L_m}$ is compact. It is convex and symmetric from the log-concavity and evenness of $\psi$. Moreover, it has nonempty interior since $\mu\neq 0$. Thus, $\overline{L_m}$ is a convex body in $\R^{n+m}$. Therefore from the assumption, for every $n\in\N$, and every symmetric convex body $M \subset \R^{n+m}$, \[\left|M\cap \frac{L_m}{\sqrt{2}}\right| \left|M\polar\cap \frac{L_m}{\sqrt{2}}\right| \leq \left|B_2^{n+m} \cap \frac{L_m}{\sqrt{2}}\right|^2.\] 
    Applying this to $M=K\oplus_2B_2^m$, one gets
    $$|(\sqrt{2}(K\oplus_2B_2^m))\cap L_m| |(\sqrt{2}(K\polar\oplus_2B_2^m))\cap L_m| \leq |\sqrt{2} B_2^{n+m}\cap L_m|^2 = |\sqrt{2}(B_2^{n}\oplus_2B_2^m)\cap L_m|^2,$$
    and passing to the limit via Lemma \ref{Convergence} gives the conclusion.
\end{proof}

\section*{Acknowledgements}
I would like to thank my supervisor Matthieu Fradelizi for reading the manuscript and making several relevant suggestions.
\section*{AI-assisted tools}
The author used an LLM as an AI-assisted tool during the preparation of this
manuscript. This includes checking computations, suggesting arguments. All
statements and proofs were verified by the author, who takes full responsibility for the content.

\end{document}